\documentclass[12pt]{article}

\usepackage[a4paper,margin=1in]{geometry}
\usepackage{amsmath,amssymb,amsthm,mathtools}
\usepackage{enumitem,booktabs,needspace}
\usepackage{microtype}
\usepackage[english]{babel}
\usepackage{indentfirst}
\usepackage{xcolor}
\usepackage[colorlinks=true,anchorcolor=blue,filecolor=blue,
            linkcolor=blue,urlcolor=blue,citecolor=blue]{hyperref}

\newtheorem{thm}{Theorem}[section]
\newtheorem{lem}[thm]{Lemma}
\theoremstyle{definition}
\newtheorem{rem}{Remark}[section]
\newtheorem{claim}{Claim}
\newcommand{\comp}[1]{\overline{#1}}

\title{A sharp sufficient condition for completely independent spanning trees\thanks{Supported
by the National Natural Science Foundation of China (No. 12261032),
Natural Science Foundation of Inner Mongolia Autonomous Region (No. 2024QN01020),
Program for Young Talents of Science and Technology in Universities of Inner Mongolia Autonomous Region (No. NJYT25037)
and Scientific Research Funding Project of Hulunbuir University (No. 2025BSJJ17).}}
\author{\textbf{Guoyan Ao$^{a}$, Xia Hong$^{b}$}\thanks{Corresponding author.
E-mail addresses: aoguoyan@163.com (G. Ao), hongxia@lynu.edu.cn (X. Hong)}\\[0.6em]
\parbox{0.96\textwidth}{\centering\footnotesize
$^a$ School of Mathematics and Physics, Hulunbuir University, Hailar, Inner Mongolia 021008, China\\[0.3em]
$^b$ Department of Mathematics, Luoyang Normal University, Luoyang, Henan 471022, China}}
\date{}

\begin{document}
\maketitle

\noindent{\large\bfseries Abstract}
P\'eterfalvi [Discrete Math. 312 (2012) 808-810] showed that, for every integer
$k\ge2$, there exists a $k$-connected graph that does not contain two completely independent spanning trees.
This result motivates further research to find structural conditions
that guarantee the existence of completely independent spanning trees.
Araki [J. Graph Theory 77 (2014) 171-179] proved that a connected graph contains
$k$ completely independent spanning trees if and only if it has a $k$ CIST-partition.
In this paper, using Araki's theorem, we prove that a connected graph $G$ of order $n\ge10k+1$ with minimum degree $\delta(G)\ge k$
contains $k$ completely independent spanning trees if $e(G)\ge\binom{n-2}{2}+2k$, where $k\ge2$ is an integer.
The bound on $e(G)$ is sharp.



\section{Introduction}

In this paper, we consider finite, simple and undirected graphs.
Let $G$ be a graph with vertex set $V(G)$ and edge set $E(G)$.
The order and size of $G$ are denoted by $|V(G)|=n$ and $|E(G)|=e(G)$, respectively.
For a vertex $v\in V(G)$, let $N_G(v)$ and $d_G(v)$ denote the set of neighbors of $v$ and the degree of $v$ in $G$, respectively.
For $X\subseteq V(G)$, write $N_G(X)=\bigcup_{v\in X}N_G(v)$.
The minimum degree and complement of $G$ are denoted by $\delta(G)$ and $\overline{G}$, respectively.
For $X\subseteq V(G)$, let $G[X]$ be the subgraph induced by $X$.
For disjoint sets $X,Y\subseteq V(G)$, let $G[X,Y]$ denote the bipartite graph with
vertex set $X\cup Y$ and all edges of $G$ between $X$ and $Y$.
In particular, isolated vertices are included in $G[X,Y]$.
We use $K_m$ to denote the complete graph of order $m$.
Let $G_1$ and $G_2$ be two vertex-disjoint graphs.
We denote by $G_1+G_2$ their disjoint union.
The join $G_1\vee G_2$ is the graph obtained from $G_1+G_2$
by adding all possible edges between $V(G_1)$ and $V(G_2)$.

Let $k\ge2$ be an integer, and let $T_1,T_2,\ldots,T_k$ be spanning trees of a graph $G$.
They are called \emph{completely independent spanning trees} (\emph{CISTs}),
if $(u,v)$-paths in $T_1,T_2,\ldots,T_k$ are pairwise edge disjoint and internally vertex disjoint
for any two distinct vertices $u,v\in V(G)$.
This notion was introduced by Hasunuma~\cite{Hasunuma2001}.
Hasunuma~\cite{Hasunuma2002} proved that the problem of determining whether a graph contains two CISTs is NP-complete
and conjectured that every $2k$-connected graph contains $k$ CISTs.
However, P\'eterfalvi~\cite{Peterfalvi2012} disproved this conjecture by constructing,
for each integer $k\ge2$, a $k$-connected graph that does not contain two CISTs.
Dirac-type, Ore-type and Fan-type conditions for two CISTs were obtained in~\cite{Araki2014,FanHongLiu14,Ma2026}, respectively.
Hong and Zhang~\cite{Hong2020} studied a Hamiltonian-type sufficient condition including neighborhood unions and intersections
for the existence of two CISTs.
Degree conditions for the existence of $k$ CISTs in general graphs and
bipartite graphs were obtained in~\cite{Hong2016,Yuan2022}, respectively.
Lalou et al.~\cite{Lalou2026} proved that the existence problem for two CISTs in split graphs is NP-complete.
For more results on CISTs, one can refer to~\cite{Ara2026, Hong2025, Chen2023, Yuan2025}.

Let $[k]=\{1,2,\ldots,k\}$.
Let $(V_1,V_2,\ldots,V_k)$ be a partition of $V(G)$ into nonempty sets.
The partition is called a \emph{$k$ CIST-partition} of $G$ if $G[V_i]$ is connected for every $i\in[k]$ and
every component of $G[V_i,V_j]$ contains a cycle for every pair of distinct $i,j\in[k]$.
Araki~\cite{Araki2014} established the following characterization of CISTs.

\begin{thm}[Araki~\cite{Araki2014}]\label{thm:Araki}
Let $G$ be a connected graph and $k\ge2$ be an integer.
Then $G$ contains $k$ completely independent spanning trees if and only if $G$ has a $k$ CIST-partition.
\end{thm}

Inspired by Theorem~\ref{thm:Araki}, we establish the following sharp sufficient condition in terms of $e(G)$
for the existence of $k$ completely independent spanning trees.

\begin{thm}\label{thm:main}
Let $G$ be a connected graph of order $n\ge10k+1$ with minimum degree $\delta(G)\ge k$, where $k\ge2$ is an integer.
If $$e(G)\ge\binom{n-2}{2}+2k,$$ then $G$ contains $k$ completely independent spanning trees.
\end{thm}

The following remark shows that the sufficient condition in terms of $e(G)$ in Theorem~\ref{thm:main} is best possible.

\begin{rem}\label{prop:sharp}
Let $k\ge2$ and $n\ge10k+1$, and let $G=K_{k-1}\vee(K_2+K_{n-k-1})$.
Let $x$ and $y$ be the two vertices of $K_2$.
Note that $d_G(x)=d_G(y)=\delta(G)=k$ and
$e(G)=\binom{n-2}{2}+2(k-1)+1=\binom{n-2}{2}+2k-1$.

Suppose, to the contrary, that $G$ contains $k$ completely independent spanning trees $T_1,T_2,\ldots,T_k$.
Note that each $T_i$ is a spanning tree and these trees are pairwise edge disjoint.
Hence, for every $v\in\{x,y\}$, we have $k\le \sum_{i=1}^k d_{T_i}(v)\le d_G(v)=k$.
It follows that $d_{T_i}(x)=d_{T_i}(y)=1$ for every $i\in[k]$.
In particular, these $k$ trees use $k$ distinct edges incident with $x$.
Since $d_G(x)=k$, every edge of $G$ incident with $x$ belongs to one of the trees.
Thus $xy\in E(T_i)$ for some $i\in[k]$.
Since both $x$ and $y$ have degree one in $T_i$,
the edge $xy$ forms a component of $T_i$,
which contradicts the connectedness of $T_i$, since $n>2$.
Therefore, $G$ does not contain $k$ completely independent spanning trees.
\end{rem}

\section{Preliminaries}

\begin{lem}\label{lem2}
Let $G$ be a graph, and let $U$ be a nonempty subset of $V(G)$.
Suppose that $|U|\ge m(\beta+1)$ and $\sum_{v\in U}d_G(v)\le\beta|U|$, where $\beta\ge0$ and $m$ is a positive integer.
Then there exists an independent set $I\subseteq U$ such that
 $|I|=m$ and $\sum_{v\in I}d_G(v)\le m\beta$.
\end{lem}

\begin{proof}
We prove the lemma by induction on $m$.
Choose a vertex $x\in U$ of minimum degree among the vertices of $U$.
By the assumption on the degree sum, we have $d_G(x)\le\frac{1}{|U|}\sum_{v\in U}d_G(v)\le\beta$.
If $m=1$, then $I=\{x\}$ is an independent set with $|I|=1$ and $\sum_{v\in I}d_G(v)=d_G(x)\le\beta$.

Suppose that $m\ge2$ and that the lemma holds with $m-1$ in place of $m$.
Let $U'=U\setminus(\{x\}\cup N_G(x))$.
Since at most $d_G(x)+1$ vertices are removed from $U$,
we have $|U|-|U'|\le d_G(x)+1\le\beta+1\le\frac{|U|}{m}$.
Then $|U'|\ge\frac{m-1}{m}|U|>0$, and hence $|U|\le\frac{m}{m-1}|U'|$.
Moreover, $$|U'|\ge|U|-d_G(x)-1\ge m(\beta+1)-d_G(x)-1=(m-1)\left(1+\frac{m\beta-d_G(x)}{m-1}\right).$$
Let $\beta'=\frac{m\beta-d_G(x)}{m-1}$. Then $\beta'=\beta+\frac{\beta-d_G(x)}{m-1}\ge0$ and $|U'|\ge (m-1)(\beta'+1)$.
By the choice of $x$, every vertex of $U\setminus U'$
has degree at least $d_G(x)$ in $G$.
Therefore,
\begin{eqnarray*}
\sum_{v\in U'}d_G(v)&=&\sum_{v\in U}d_G(v)-\sum_{v\in U\setminus U'}d_G(v)\\
&\le& \beta|U|-d_G(x)(|U|-|U'|)\\
&=& d_G(x)|U'|+(\beta-d_G(x))|U|\\
&\le& \left(d_G(x)+\frac{m}{m-1}(\beta-d_G(x))\right)|U'|\\
&=& \beta'|U'|.
\end{eqnarray*}
Applying the induction hypothesis to $G$, $U'$ and $\beta'$, we obtain an independent set $I'\subseteq U'$ such that
$|I'|=m-1$ and $\sum_{v\in I'}d_G(v)\le (m-1)\beta'=m\beta-d_G(x)$.

Let $I=I'\cup\{x\}$. By the definition of $U'$, no vertex of $I'$ is adjacent to $x$.
Hence $I$ is an independent set and $|I|=m$.
Furthermore, $$\sum_{v\in I}d_G(v)=d_G(x)+\sum_{v\in I'}d_G(v)\le d_G(x)+m\beta-d_G(x)=m\beta.$$
This completes the proof.
\end{proof}

We will use the following classical theorem of Hall~\cite{Hall1935},
which characterizes bipartite graphs having a matching that saturates
one of the partite sets.

\begin{lem}[Hall~\cite{Hall1935}]\label{lem:Hall}
Let $G$ be a bipartite graph with bipartition $(X,Y)$.
Then $G$ has a matching saturating $X$ if and only if $|N_G(S)|\ge |S|$ for every $S\subseteq X$.
\end{lem}

\section{Proof of Theorem~\ref{thm:main}}
\begin{proof}[Proof of Theorem~\ref{thm:main}]
Let $k\ge2$ be an integer, and let $G$ be a connected graph of order $n\ge10k+1$
with $\delta(G)\ge k$ and $e(G)\ge\binom{n-2}{2}+2k$.
Let $F=\comp G$.
The edge assumption implies that $$e(F)=\binom n2-e(G)\le2n-2k-3.$$
Let $Q=\{v\in V(G):d_G(v)<6k-2\}$, $q=|Q|$, $H=F-Q$ and $m=e(H)$.

\begin{claim}\label{cl1}
$q\le4$ and $m\le\mu_q$, where
$\mu_q=(2-q)n+(6q-2)k+(q^2-5q-6)/2$.
\end{claim}

\begin{proof}[Proof]
For every $v\in Q$, we have $d_G(v)\le6k-3$ and hence
$d_F(v)=n-1-d_G(v)\ge n-6k+2$.
Suppose, to the contrary, that $q\ge 5$, and let $X\subseteq Q$ with $|X|=5$.
Then
$$
e(F)\ge\sum_{v\in X}d_F(v)-e(F[X])
\ge5(n-6k+2)-10=5n-30k.
$$
Note that $e(F)\le2n-2k-3$. It follows that $3n\le28k-3$.
However, $n\ge 10k+1$ implies that $3n\ge 30k+3>28k-3$, a contradiction.
Thus $q\le4$.

Moreover, $m=e(H)=e(F)-\sum_{v\in Q}d_F(v)+e(F[Q])$.
Since $e(F[Q])\le\binom q2$, we obtain
\begin{eqnarray*}
m&\le& 2n-2k-3-q(n-6k+2)+\binom{q}{2}\\
&=& (2-q)n+(6q-2)k+\frac{q^2-5q-6}{2}\\
&=& \mu_q.
\end{eqnarray*}
\end{proof}

\begin{claim}\label{cl2}
There are pairwise disjoint subsets $Q_1,Q_2,\ldots,Q_k$ of $Q$ with
$Q=Q_1\cup Q_2\cup\cdots\cup Q_k$, and pairwise disjoint sets
$D_1,D_2,\ldots,D_k\subseteq V(G)\setminus Q$ such that the following statements hold.
Here $D=\bigcup_{i=1}^kD_i$, and some of the sets $Q_i$ may be empty.\\
(i) $|D|\le qk$.\\
(ii) For every $i\in[k]$, each component of $G[Q_i]$ is joined to $D_i$ by an edge of $G$.\\
(iii) For any two distinct $i,j\in[k]$, each component of $G[Q_i,Q_j]$ is joined to $D_i\cup D_j$
by an edge of $G[Q_i\cup D_i,Q_j\cup D_j]$.
\end{claim}

\begin{proof}[Proof]
By Claim~\ref{cl1}, we have $q\le4$.
If $k=2$ and $q=4$, then by Claim~\ref{cl1}, we have $$0\le m\le\mu_4=39-2n\le-3,$$ a contradiction.
Thus $q\le3$ when $k=2$, and hence $q\le k+1$ for every $k\ge2$.

If $q=0$, let $Q_i=D_i=\varnothing$ for every $i\in[k]$.
Then all three statements hold.

Suppose that $q=1$, and write $Q=\{x_1\}$.
Since $d_G(x_1)\ge k$, choose distinct neighbors $u_1,u_2,\ldots,u_k$ of $x_1$.
Let $Q_1=Q$, $Q_i=\varnothing$ for every $i\ge2$, and let $D_i=\{u_i\}$ for every $i\in[k]$.
Then $|D|=k=qk$.
The edge $x_1u_1$ verifies (ii), and the edge $x_1u_j$ verifies (iii) for each $j\ge2$.
Thus the claim holds when $q\le1$.

Suppose now that $2\le q\le4$.
Write $Q=\{x_1,x_2,\ldots,x_q\}$, where
$d_G(x_1)\le d_G(x_2)\le\cdots\le d_G(x_q)$.
We first construct pairwise disjoint sets $D_1^0,D_2^0,\ldots,D_k^0$.
Let
$$
A=N_G(x_1)\setminus\{x_2\},
\qquad
B=N_G(x_2)\setminus\{x_1\},
$$
and write $a=|A|$ and $b=|B|$.
Since $d_G(x_1)\le d_G(x_2)$, we have $a\le b$.
If $x_1x_2\notin E(G)$, then $d_G(x_1)=a$ and $d_G(x_2)=b$. Thus $a,b\ge k$.
Suppose that $x_1x_2\in E(G)$. Then $d_G(x_1)=a+1$ and $d_G(x_2)=b+1$, and hence $a,b\ge k-1$.
Moreover, $d_F(x_1)=n-2-a$ and $d_F(x_2)=n-2-b$.
Since $x_1x_2\notin E(F)$, we have
$2n-4-a-b=d_F(x_1)+d_F(x_2)\le e(F)\le 2n-2k-3$.
Thus $a+b\ge2k-1$.
Since $a\le b$, we have $2b\ge a+b\ge2k-1$, and so $b\ge k$.
Hence either $a,b\ge k$, or $x_1x_2\in E(G)$, $a=k-1$, and $b\ge k$.

If $a,b\ge k$, choose distinct vertices $u_1,u_2,\ldots,u_k\in A$, and let $I=\{i\in[k]:u_i\in B\}$.
Since $|B\setminus\{u_1,u_2,\ldots,u_k\}|=b-|I|\ge k-|I|$,
choose distinct vertices $v_i\in B\setminus\{u_1,u_2,\ldots,u_k\}$ for $i\in[k]\setminus I$.
For every $i\in I$, let $D_i^0=\{u_i\}$, and for every $i\notin I$, let
$D_i^0=\{u_i,v_i\}$.
Then both $x_1$ and $x_2$ have a neighbor in every $D_i^0$.

Next, we consider the case where $a=k-1$ and $b\ge k$.
In this case $x_1x_2\in E(G)$.
Write $A=\{u_2,u_3,\ldots,u_k\}$, and let
$I=\{i\in\{2,3,\ldots,k\}:u_i\in B\}$.
Since $|B\setminus A|=b-|I|\ge k-|I|$, choose distinct vertices
$v_i\in B\setminus A$ for all $i\in[k]\setminus I$.
Let $D_1^0=\{v_1\}$.
For $i\ge2$, let $D_i^0=\{u_i\}$ if $i\in I$, and let
$D_i^0=\{u_i,v_i\}$ otherwise.
Then both $x_1$ and $x_2$ have a neighbor in $D_i^0$ for every $i\ge2$,
and the unique component of $G[\{x_1,x_2\}]$ is joined to $D_1^0$ by the edge $x_2v_1$.

In both cases, the sets $D_1^0,D_2^0,\ldots,D_k^0$ are pairwise disjoint subsets of
$V(G)\setminus\{x_1,x_2\}$. Moreover, if
$D^0=\bigcup_{i=1}^kD_i^0$, then $|D^0|\le2k$,
every component of $G[\{x_1,x_2\}]$ is joined to $D_1^0$, and both
$x_1$ and $x_2$ have a neighbor in $D_i^0$ for every $i\ge2$.

We next give degree bounds for $x_3$ and $x_4$ when these vertices exist.
For $j\in\{3,4\}$ with $j\le q$, let $X_j=\{x_1,x_2,\ldots,x_j\}$.
Since $\sum_{v\in X_j}d_F(v)\le e(F)+e(F[X_j])\le 2n-2k-3+\binom{j}{2}$,
we have
$$\sum_{v\in X_j}d_G(v)=j(n-1)-\sum_{v\in X_j}d_F(v)\ge(j-2)n+2k+3-j-\binom{j}{2}.$$
Recall that $d_G(x_1)\le d_G(x_2)\le\cdots\le d_G(x_q)$.
Thus $\sum_{v\in X_j}d_G(v)\le j d_G(x_j)$.
It follows that $d_G(x_3)\ge\left\lceil\frac{n+2k-3}{3}\right\rceil\ge4k$ when $q\ge3$.
If $q=4$, then $k\ge3$ by the preceding observation, and hence
$d_G(x_4)\ge\left\lceil\frac{2n+2k-7}{4}\right\rceil\ge4k+3$.

For every $i\in\{2,3,\ldots,k\}$, let $Q_i=Q\cap D_i^0$,
and let $Q_1=Q\setminus\bigcup_{i=2}^k Q_i$.
Since $D_1^0,D_2^0,\ldots,D_k^0$ are pairwise disjoint,
$Q_1,Q_2,\ldots,Q_k$ are pairwise disjoint and their union is $Q$.
Moreover, $x_1,x_2\notin D^0$, and hence $x_1,x_2\in Q_1$.
Since $D_1^0,D_2^0,\ldots,D_k^0$ are pairwise disjoint, $Q\cap D_1^0\subseteq Q_1$.
For $i\ge2$, we have $Q\cap D_i^0=Q_i$.
Hence $Q\cap D_i^0\subseteq Q_i$ for every $i\in[k]$.

We now show that one can sequentially choose pairwise distinct vertices
$$w_{t,1},w_{t,2},\ldots,w_{t,k}\in N_G(x_t)\setminus
\left(Q\cup D^0\cup\{w_{h,i}:3\le h<t,\ i\in[k]\}\right)$$
for every $t\in\{3,4,\ldots,q\}$.
Note that
\begin{eqnarray*}
&&\left|N_G(x_t)\cap\left(Q\cup D^0\cup\{w_{h,i}:3\le h<t,\ i\in[k]\}\right)\right|\\
&&\qquad\le |Q\setminus\{x_t\}|+|D^0|+(t-3)k\\
&&\qquad\le q-1+2k+(t-3)k\\
&&\qquad=(t-1)k+q-1.
\end{eqnarray*}
It follows that
$$\left|N_G(x_t)\setminus\left(Q\cup D^0\cup\{w_{h,i}:3\le h<t,\ i\in[k]\}\right)\right|
\ge d_G(x_t)-\bigl((t-1)k+q-1\bigr).$$
For $t=3$, since $q\le k+1$ and $d_G(x_3)\ge4k$, we have
$d_G(x_3)-(2k+q-1)\ge4k-(2k+q-1)=2k-q+1\ge k$.
If $t=4$, then $q=4$. Recall that $d_G(x_4)\ge 4k+3$.
Hence $d_G(x_4)-(3k+3)\ge(4k+3)-(3k+3)=k$.
Thus, for each $t\in\{3,\ldots,q\}$, we can find $k$ distinct vertices $w_{t,1},\ldots,w_{t,k}$ in
$N_G(x_t)\setminus (Q\cup D^0\cup\{w_{h,i}: 3\le h<t,\ i\in[k]\})$.

For every $i\in[k]$, let
$$
D_i=(D_i^0\setminus Q)\cup\{w_{t,i}:3\le t\le q\}.
$$
When $q=2$, the second set is empty.
Then $D_1,D_2,\ldots,D_k$ are pairwise disjoint subsets of $V(G)\setminus Q$, and
$|D|\le|D^0|+(q-2)k\le2k+(q-2)k=qk$.
Hence (i) holds.

Fix $i\in[k]$, and let $K$ be a component of $G[Q_i]$.
If $K$ contains a vertex $x_t$ with $t\ge3$, then the edge $x_tw_{t,i}$ joins $K$ to $D_i$.
Otherwise, $V(K)\subseteq\{x_1,x_2\}$ and $i=1$.
Then $K$ is a component of $G[\{x_1,x_2\}]$.
By the construction of $D_1^0$, there is an edge $vu\in E(G)$ such that $v\in V(K)$ and $u\in D_1^0$.
Suppose that $u\in Q$. Then $u\in Q\cap D_1^0\subseteq Q_1$.
Since $v\in V(K)$ and $uv\in E(G)$, the vertices $u$ and $v$ belong to the same component of $G[Q_1]$.
Hence $u\in V(K)$.
However, $V(K)\cap D^0=\varnothing$, since
$V(K)\subseteq\{x_1,x_2\}$ and $x_1,x_2\notin D^0$.
This contradicts $u\in V(K)$ and $u\in D_1^0\subseteq D^0$.
Therefore, $u\in D_1^0\setminus Q\subseteq D_1$.
Thus $K$ is joined to $D_1$. This proves (ii).

Finally, fix distinct $i,j\in[k]$, and let $K$ be a component of $G[Q_i,Q_j]$.
If $K$ contains a vertex $x_t$ with $t\ge3$ and $x_t\in Q_i$, then the edge $x_tw_{t,j}$ joins $K$ to $D_j$.
The case $x_t\in Q_j$ is symmetric.
Suppose that $K$ contains no vertex $x_t$ with $t\ge3$.
Then $V(K)\subseteq\{x_1,x_2\}$.
Since $x_1,x_2\in Q_1$ and $K$ is a nonempty component of
$G[Q_i,Q_j]$, one of $i$ and $j$ is equal to $1$.
Let $h$ denote the other index.
Since both $x_1$ and $x_2$ belong to $Q_1$, no edge between them
belongs to the bipartite graph $G[Q_1,Q_h]$.
Therefore, $K$ consists of a single vertex $x_s\in\{x_1,x_2\}$.
By the construction of $D_h^0$, the vertex $x_s$ has a neighbor $u\in D_h^0$.
Suppose that $u\in Q$.
Since $h\ge2$, we have $u\in Q\cap D_h^0=Q_h$.
Therefore, $x_su$ is an edge of $G[Q_1,Q_h]=G[Q_i,Q_j]$, and hence
$u$ and $x_s$ belong to the same component $K$.
This contradicts $V(K)=\{x_s\}$.
Hence, $u\in D_h^0\setminus Q\subseteq D_h$.
Thus the edge $x_su$ joins $K$ to $D_h\subseteq D_i\cup D_j$.
This proves (iii) and completes the proof of Claim~\ref{cl2}.
\end{proof}

By Claim~\ref{cl2}, for $i\in[k]$, we choose sets $Q_i$ and $D_i$ satisfying the stated conditions,
and let $D=\bigcup_{i=1}^k D_i$.
Since $q\le4<n$, $V(G)\setminus Q$ is nonempty.
Choose $z\in V(G)\setminus Q$ whose degree in $G$ is minimum among the vertices of $V(G)\setminus Q$, and let $d=d_G(z)$.
Then $d\ge6k-2$, and
\begin{equation}\label{eq0}
d_H(z)=d_F(z)-|N_F(z)\cap Q|=n-1-d-|N_F(z)\cap Q|\ge n-q-d-1.
\end{equation}
\begin{claim}\label{cl3}
There exists a set $C\subseteq V(G)\setminus(Q\cup D\cup\{z\})$ such that
$|C|=2k$, $G[C]$ is complete, and
$\sum_{v\in C}d_H(v)\le\frac{2k(2m-d_H(z))}{n-qk-q-1}.$
\end{claim}

\begin{proof}[Proof]
Let $U=V(G)\setminus(Q\cup D\cup\{z\})$.
By Claim~\ref{cl2}, we have $|D|\le qk$.
Hence $|U|\ge n-|Q|-|D|-1\ge n-qk-q-1$.
Since $q\le4$ and $n\ge10k+1$, we have $n-qk-q-1\ge n-4k-5\ge6k-4>0$.
Moreover, $U\subseteq V(H)\setminus\{z\}$, and hence
$$
\sum_{v\in U}d_H(v)\le \sum_{v\in V(H)\setminus\{z\}}d_H(v)
=2m-d_H(z)
\le \frac{2m-d_H(z)}{n-qk-q-1}|U|.
$$
By Claim~\ref{cl1}, we have $m\le\mu_q$.
Since $n\ge10k+1$, $0\le q\le4$ and $k\ge2$, we obtain
\begin{eqnarray*}
&&(n-qk-q-1)^2-2k\bigl(n-qk-q-1+2m-d_H(z)\bigr)\\
&&\quad\ge (n-qk-q-1)^2-2k\bigl(n-qk-q-1+2\mu_q\bigr)\\
&&\quad=(n-10k-1)^2+\bigl((10+2q)k-2q\bigr)(n-10k-1)\\
&&\quad\quad+\bigl((q-1)^2+7\bigr)k^2+4(1-q)k+q^2\\
&&\quad\ge (n-10k-1)^2+\bigl(10k+2q(k-1)\bigr)(n-10k-1)\\
&&\quad\quad +7k^2-12k\\
&&\quad>0.
\end{eqnarray*}
Therefore, $n-qk-q-1>2k\left(1+\frac{2m-d_H(z)}{n-qk-q-1}\right)$,
and hence $|U|>2k\left(1+\frac{2m-d_H(z)}{n-qk-q-1}\right)$.
Applying Lemma~\ref{lem2} to the graph $H$ and the set $U$, we obtain an independent set $C\subseteq U$ such that
$|C|=2k$ and $\sum_{v\in C}d_H(v)\le\frac{2k(2m-d_H(z))}{n-qk-q-1}$.
Since $H=F-Q$ and $C\cap Q=\varnothing$, $C$ is an independent set in $F$.
Thus $G[C]$ is a complete graph.
This proves Claim~\ref{cl3}.
\end{proof}

By Claim~\ref{cl3}, choose $C=\{a_1,b_1,a_2,b_2,\ldots,a_k,b_k\}\subseteq V(G)\setminus(Q\cup D\cup\{z\})$
such that $G[C]$ is complete and
$\sum_{c\in C}d_H(c)\le\frac{2k(2m-d_H(z))}{n-qk-q-1}$.
For each $i\in[k]$, let $C_i=\{a_i,b_i\}$, $R_i=\{v\in V(G)\setminus Q: N_G(v)\cap C_i=\varnothing\}$ and $R=\bigcup_{i=1}^kR_i$.
For $v\in R$, let $I(v)=\{i\in[k]: v\in R_i\}$, $\rho(v)=|I(v)|$,
and define $$\Omega=\{(v,i): v\in R,\ i\in I(v)\}.$$
Finally, let $r=|R|$ and $s=|\Omega|=\sum_{i=1}^k|R_i|=\sum_{v\in R}\rho(v)$.
By the definition of $R$, we have $\rho(v)\geq 1$ for every $v\in R$, and hence $s\geq r$.
Since $G[C]$ is complete, no vertex of $C$ belongs to any $R_i$, and therefore
$C\cap R=\varnothing$.

For every $(v,i)\in\Omega$, neither $va_i$ nor $vb_i$ is an edge of $G$.
Since $v,a_i,b_i\notin Q$, both edges belong to $H$.
The resulting $2s$ edges are pairwise distinct. Hence
$$
2s\le\sum_{c\in C}d_H(c)
\le\frac{2k(2m-d_H(z))}{n-qk-q-1},
$$
and therefore
\begin{equation}\label{eq1}
s(n-qk-q-1)\le k(2m-d_H(z)).
\end{equation}
In particular, since $d_H(z)\ge0$ and $m\le\mu_q$, we have
\begin{equation}\label{eq2}
s\le\frac{2k\mu_q}{n-qk-q-1}.
\end{equation}

Let $U_0=V(G)\setminus(C\cup D\cup Q\cup R)$.
By the definition of $R$, every vertex of $U_0$ has a neighbor in each $C_i$.

\begin{claim}\label{cl4}
There exist pairwise distinct vertices $z_{v,i}\in U_0$, indexed by $(v,i)\in\Omega$,
such that $vz_{v,i}\in E(G)$ for every $(v,i)\in\Omega$.
\end{claim}

\begin{proof}[Proof]
The claim is immediate if $\Omega=\varnothing$. Hence, assume that $\Omega\ne\varnothing$.
Define a bipartite graph $J$ with bipartition $(\Omega,U_0)$ in which
$(v,i)\in\Omega$ is adjacent to $u\in U_0$ if and only if $vu\in E(G)$.
We first show that $J$ has a matching saturating $\Omega$.

Suppose, to the contrary, that no such matching exists.
By Lemma~\ref{lem:Hall}, there is a nonempty set $S\subseteq\Omega$ such that
\begin{equation}\label{eq3}
|N_J(S)|\le |S|-1.
\end{equation}

Let $X=\{v\in R: (v,i)\in S\text{ for some }i\in[k]\}$, $t=|X|$, and let
$\Omega_X=\{(v,i)\in\Omega: v\in X\}$, $\rho(X)=|\Omega_X|=\sum_{v\in X}\rho(v)$.
Clearly, $S\subseteq\Omega_X$. Moreover, for each $v\in X$ and $i\in I(v)$, $N_J((v,i))=N_G(v)\cap U_0$.
Since $S$ contains at least one pair with first coordinate $v$ for each $v\in X$, it follows that $N_J(S)=N_J(\Omega_X)=N_G(X)\cap U_0$.
Let $W=N_G(X)\cap U_0$.
By \eqref{eq3} and $S\subseteq\Omega_X$, we have $|W|=|N_J(S)|\le |S|-1\le |\Omega_X|-1=\rho(X)-1$.
Moreover, since $\rho(v)\ge1$ for every $v\in R$ and
$X\subseteq R$, we have $s-\rho(X)=\sum_{v\in R\setminus X}\rho(v)\ge |R\setminus X|=r-t$,
and hence
\begin{equation}\label{eq4}
r+|W|\le s+t-1.
\end{equation}

Let $Y=U_0\setminus W$. By Claim~\ref{cl2} (i) and~\eqref{eq4},
$|Y|\ge n-2k-|D|-q-r-|W|\ge n-(q+2)k-q-s-t+1$.
Since there is no edge of $G$ between $X$ and $Y$ and $X\cup Y\subseteq V(G)\setminus Q$,
all $t|Y|$ edges between $X$ and $Y$ belong to $H$.
By the definitions of $R_i$ and $\Omega$, there are at least $2s$ edges of $H$ between $C$ and $R$.
Note that $X\subseteq R$, $Y\subseteq U_0$ and $U_0\cap(C\cup R)=\varnothing$.
Then the edges of $H$ between $X$ and $Y$ are distinct from those between $C$ and $R$.
Hence,
\begin{equation}\label{eq5}
m\ge 2s+t|Y|\ge2s+t\bigl(n-(q+2)k-q-s-t+1\bigr).
\end{equation}

Fix $v\in X$.
If $u\in N_G(v)\setminus U_0$, then, by the definition of $U_0$, we have $u\in C\cup D\cup Q\cup R$.
On the other hand, if $u\in N_G(v)\cap U_0$, then $u\in N_G(X)\cap U_0=W$.
Therefore, $$N_G(v)\subseteq C\cup D\cup Q\cup R\cup W.$$
For each $i\in I(v)$, we have $v\in R_i$, and hence $N_G(v)\cap C_i=\varnothing$.
Note that the sets $C_i$ are pairwise disjoint, $|C_i|=2$ and $|I(v)|=\rho(v)$.
It follows that $|N_G(v)\cap C|\le 2k-2\rho(v)$.
Moreover, $|N_G(v)\cap D|\le |D|$, $|N_G(v)\cap Q|\le q$ and $|N_G(v)\cap W|\le |W|$.
Since $v\in X\subseteq R$, $|R|=r$ and $G$ is simple, $|N_G(v)\cap R|\le r-1$.
By Claim~\ref{cl2} (i), \eqref{eq4} and $\rho(v)\geq 1$, we have
\begin{eqnarray*}
d_G(v)&=& |N_G(v)|\\
&\le& |N_G(v)\cap C|+|N_G(v)\cap D| +|N_G(v)\cap Q|\\
&&+|N_G(v)\cap R|+|N_G(v)\cap W|\\
&\le& 2k-2\rho(v)+|D|+q+(r-1)+|W|\\
&\le& (q+2)k+q+s+t-4.
\end{eqnarray*}
Since $v\notin Q$ and $z$ has minimum degree among the vertices of $V(G)\setminus Q$,
\begin{equation}\label{eq6}
6k-2\le d=d_G(z)\le d_G(v)
\le(q+2)k+q+s+t-4.
\end{equation}
Since $S\ne\varnothing$ and $X\subseteq R$, we have $1\le t\le r$.
Moreover, since $\rho(v)\ge1$ for every $v\in R$, we have $s=\sum_{v\in R}\rho(v)\ge r$.
Thus, $1\le t\le r\le s$.

For each $q\in\{0,1,2,3,4\}$, define
$$
f_q(t)=2s+t\bigl(n-(q+2)k-q-s-t+1\bigr)-\mu_q
$$
and
$$
g_q(s)=s\bigl(n-(q+2)k-q-2s+3\bigr)-\mu_q.
$$
By Claim~\ref{cl1} and~\eqref{eq5}, we have $f_q(t)\le0$.

\medskip
\noindent\textbf{Case 1.} $q=0$.

Then $4(n-1)-2\mu_0=4k+2>0$, and hence $\frac{2\mu_0}{n-1}<4$.
By~\eqref{eq2}, we have $s\le\frac{2k\mu_0}{n-1}<4k$, and hence $s\le4k-1$.
If $t\le2$, then by~\eqref{eq6}, $6k-2\le2k+s+t-4\le6k-3,$ a contradiction.
Hence $3\le t\le s$.

Since $f''_0(t)=-2<0$, $f_0$ is a concave function on $[3,s]$.
Since $n\geq 10k+1$, we have $$f_0(3)=n-4k-s-3\ge n-4k-(4k-1)-3=n-8k-2>0.$$
Moreover,
$$f_0(s)=s\bigl(n-2k-2s+3\bigr)-\mu_0=g_0(s).$$
Since $3\le s\le4k-1$ and $g_0''(s)=-4<0$, $g_0$ is a concave function on $[3,4k-1]$.
Furthermore, $g_0(3)=n-4k-6>0$ and $g_0(4k-1)=(4k-3)(n-10k-1)+6k-5>0$.
This implies that $g_0(s)>0$, and hence $f_0(s)>0$.
Therefore, $f_0(t)>0$ for $3\le t\le s$. This contradicts $f_0(t)\le0$.

\medskip
\noindent\textbf{Case 2.} $1\le q\le4$ and $t\ge2$.

For $q=1$, since $10(n-k-2)-6\mu_1=4n-34k+10\ge6k+14>0$,
we have $\frac{2\mu_1}{n-k-2}<\frac{10}{3}$.
By~\eqref{eq2}, $s\le\frac{2k\mu_1}{n-k-2}<\frac{10k}{3}=\ell_1$.
For $q=2$, since $5(n-2k-3)-4\mu_2=5n-50k+9\ge14>0$,
it follows from~\eqref{eq2} that $s\le\frac{2k\mu_2}{n-2k-3}<\frac{5k}{2}=\ell_2$.
For $q=3$, since $n-3k-4-\mu_3=2n-19k+2\ge k+4>0$,
by~\eqref{eq2}, we have $s\le\frac{2k\mu_3}{n-3k-4}<2k=\ell_3$.
Finally, for $q=4$, since $n-4k-5-2\mu_4=5n-48k+5\ge2k+10>0$,
it follows from~\eqref{eq2} that $s\le\frac{2k\mu_4}{n-4k-5}<k=\ell_4$.
Therefore, $2\le t\le s<\ell_q$.

Note that $f_q$ is a concave function on $[2,s]$, and
$$f_q(2)=2n-2(q+2)k-2q-2-\mu_q.$$
Moreover, we have $f_q(s)=g_q(s)$.
For fixed $k$ and $q$, both $f_q(2)$ and $g_q(\ell_q)$ are increasing functions of $n$.
For $n=10k+1$, their values are given below.

\begin{center}
\renewcommand{\arraystretch}{1.2}
\begin{tabular}{ccll}
\toprule
$q$ & $\ell_q$ & $f_q(2)$ & $g_q(\ell_q)$\\
\midrule
$1$ & $10k/3$ & $2$ & $10k^2/9-4k+4$\\
$2$ & $5k/2$ & $2k+2$ & $5k^2/2-5k+6$\\
$3$ & $2k$ & $4k+1$ & $2k^2-4k+7$\\
$4$ & $k$ & $6k-1$ & $2k^2-2k+7$\\
\bottomrule
\end{tabular}
\end{center}
For $k\ge2$, the table shows that $f_q(2)>0$ and $g_q(\ell_q)>0$ when $n=10k+1$.
This implies that $$f_q(2)>0$$ and $g_q(\ell_q)>0$ for all $n\ge10k+1$.
Moreover, $g_q(2)=f_q(2)>0$.
Since $g_q$ is concave on $[2,\ell_q]$ and $2\le s<\ell_q$, we have $g_q(s)\ge\min\{g_q(2),g_q(\ell_q)\}>0$.
Hence, $$f_q(s)=g_q(s)>0.$$
Recall that $f_q$ is concave on $[2,s]$ and $2\le t\le s$.
Then $f_q(t)\ge\min\{f_q(2),f_q(s)\}>0$, which contradicts $f_q(t)\le0$.

\medskip
\noindent\textbf{Case 3.} $1\le q\le4$ and $t=1$.

Let $X=\{v\}$. By~\eqref{eq6}, we have $s\ge(4-q)k-q+1$.
Moreover, setting $t=1$ in~\eqref{eq5}, we obtain
\begin{equation}\label{eq7}
m\ge n-(q+2)k-q+s.
\end{equation}
Next, we consider the four possible values of $q$.

\smallskip
\noindent\textbf{Subcase 3.1.} $q=1$.

In this case, $s\ge3k$. By~\eqref{eq6}, we have $d=d_G(z)\le3k+s-2$.
Moreover, Claim~\ref{cl1} implies that $m\le n+4k-5$, and~\eqref{eq0} implies that $d_H(z)\ge n-2-d$.
Combining these inequalities with~\eqref{eq1}, we obtain
$$s(n-k-2)\le k\bigl(2m-d_H(z)\bigr)\le k\bigl(n+8k+d-8\bigr)\le k\bigl(n+11k+s-10\bigr).$$
Hence $s(n-2k-2)\le k(n+11k-10)$.
Using $s\ge3k$, we have $3(n-2k-2)\le n+11k-10$, and hence $2n\le17k-4$, which contradicts $n\ge10k+1$.

\smallskip
\noindent\textbf{Subcase 3.2.} $q=2$.

In this case, $s\ge2k-1$. By~\eqref{eq6}, we have
$d=d_G(z)\le4k+s-1$. Moreover, Claim~\ref{cl1} implies that
$m\le10k-6$, and~\eqref{eq0} implies that
$d_H(z)\ge n-3-d$. Combining these inequalities with~\eqref{eq1},
we obtain
$$s(n-2k-3)\le k\bigl(2m-d_H(z)\bigr)\le k\bigl(20k-n+d-9\bigr)\le k\bigl(24k-n+s-10\bigr).$$
Hence, $s(n-3k-3)\le k(24k-n-10)$.
Since $n-3k-3>0$ and $s\ge2k-1$, we have $(2k-1)(n-3k-3)\le k(24k-n-10)$.
On the other hand,
$(2k-1)(n-3k-3)-k(24k-n-10)=(3k-1)n-30k^2+7k+3\ge(3k-1)(10k+1)-30k^2+7k+3=2>0,$
a contradiction.

\smallskip
\noindent\textbf{Subcase 3.3.} $q=3$.

In this case, $s\ge k-2$. By~\eqref{eq7} and $n\ge 10k+1$, we have $m\ge n-5k+s-3\ge n-4k-5\ge 6k-4$.
However, Claim~\ref{cl1} implies that $m\le16k-n-6\le 6k-7$, a contradiction.

\smallskip
\noindent\textbf{Subcase 3.4.} $q=4$.

In this case, $s\ge1$. By~\eqref{eq7} and $n\ge 10k+1$, we have $m\ge n-6k-4+s\ge n-6k-3\ge 4k-2$.
On the other hand, Claim~\ref{cl1} implies that $m\le22k-2n-5\leq 2k-7$, a contradiction.

The preceding arguments show that $J$ has a matching saturating $\Omega$.
Fix such a matching. For each $(v,i)\in\Omega$, let $z_{v,i}$ be the vertex matched to $(v,i)$.
Then $z_{v,i}\in N_G(v)\cap U_0$ for every $(v,i)\in\Omega$, and all these vertices are pairwise distinct.
This proves Claim~\ref{cl4}.
\end{proof}

For each $i\in[k]$, let $Z_i=\{z_{v,i}:v\in R_i\}$.
By Claim~\ref{cl4}, the sets $Z_1,Z_2,\ldots,Z_k$ are pairwise disjoint, $|Z_i|=|R_i|$ and
$\bigcup_{i=1}^k Z_i\subseteq U_0$.
In particular, $\bigcup_{i=1}^k Z_i\subseteq V(G)\setminus(Q\cup R)$,
and every vertex of $\bigcup_{i=1}^k Z_i$ has a neighbor in $C_j$ for every $j\in[k]$.

By Claim~\ref{cl2}, the choice of $C$, and Claim~\ref{cl4}, the sets
$Q_i\cup D_i\cup C_i\cup Z_i$ for $i\in[k]$ are pairwise disjoint.
For each $i\in\{2,3,\ldots,k\}$, let
$$V_i=Q_i\cup D_i\cup C_i\cup Z_i, $$
and let
$$V_1=V(G)\setminus\bigcup_{i=2}^kV_i.$$
Then $Q_1\cup D_1\cup C_1\cup Z_1\subseteq V_1$.
It follows that $(V_1,V_2,\ldots,V_k)$ is a partition of $V(G)$ such that
$V_i\cap Q=Q_i$ and $Q_i\cup D_i\cup C_i\cup Z_i\subseteq V_i$ for every $i\in[k]$.
Since $C_i\subseteq V_i$ and $|C_i|=2$, each $V_i$ is nonempty.

\begin{claim}\label{cl5}
The partition $(V_1,V_2,\ldots,V_k)$ is a $k$ CIST-partition of $G$.
\end{claim}

\begin{proof}[Proof]
We first prove that $G[V_i]$ is connected for every $i\in[k]$.
Fix $i\in[k]$, and let $L_i$ be the component of $G[V_i]$ containing $C_i$.
Since $G[C_i]$ consists of the edge $a_ib_i$, the component $L_i$ is well defined.

Let $v\in V_i\setminus(Q\cup C_i)$.
If $v\notin R_i$, then $v$ has a neighbor in $C_i$, and hence $v\in V(L_i)$.
If $v\in R_i$, then $vz_{v,i}\in E(G)$ and $z_{v,i}\in Z_i\subseteq V_i$.
Since $z_{v,i}\notin Q\cup R$, it has a neighbor $c\in C_i$.
Thus, $vz_{v,i}c$ is a path in $G[V_i]$ joining $v$ to $C_i$, and hence $v\in V(L_i)$.
Since $C_i\subseteq V(L_i)$, it follows that
$$V_i\setminus Q\subseteq V(L_i).$$
Let $K$ be any component of $G[Q_i]$.
By Claim~\ref{cl2} (ii), there is an edge of $G$ with one endvertex in $V(K)$ and the other in $D_i$.
Since $D_i\subseteq V_i\setminus Q\subseteq V(L_i)$ and $K$ is connected, we have $V(K)\subseteq V(L_i)$.
Since $K$ was an arbitrary component of $G[Q_i]$, we have $$Q_i\subseteq V(L_i).$$
Note that $V_i\cap Q=Q_i$. Then $V_i=(V_i\setminus Q)\cup Q_i\subseteq V(L_i).$
Since $L_i$ is a component of $G[V_i]$, we also have
$V(L_i)\subseteq V_i$. Thus, $V(L_i)=V_i$, and hence $G[V_i]$ is connected.

Next, fix distinct $i,j\in[k]$.
Since $G[C]$ is complete, we have $G[C_i,C_j]\cong K_{2,2}$.
Thus, $G[C_i,C_j]$ is connected and contains the cycle $a_i a_j b_i b_j a_i$.
Let $L_{ij}$ be the component of $G[V_i,V_j]$ containing $C_i\cup C_j$.

Let $v\in V_i\setminus(Q\cup C_i)$.
If $v\notin R_j$, then $v$ has a neighbor in $C_j$, and hence $v\in V(L_{ij})$.
If $v\in R_j$, then $vz_{v,j}\in E(G)$ and $z_{v,j}\in Z_j\subseteq V_j$.
Since $z_{v,j}\notin Q\cup R$, it has a neighbor $c\in C_i$.
Thus, $vz_{v,j}c$ is a path in $G[V_i,V_j]$ joining $v$ to $C_i$, and hence $v\in V(L_{ij})$.
By the same argument, every vertex of $V_j\setminus(Q\cup C_j)$ belongs to $V(L_{ij})$.
Since $C_i\cup C_j\subseteq V(L_{ij})$, we have
$$(V_i\cup V_j)\setminus Q\subseteq V(L_{ij}).$$
Let $K'$ be any component of $G[Q_i,Q_j]$.
By Claim~\ref{cl2} (iii), there is an edge of $G[Q_i\cup D_i,Q_j\cup D_j]$
with one endvertex in $V(K')$ and the other in $D_i\cup D_j$.
The endvertex of this edge that lies in $D_i\cup D_j$ belongs to $(V_i\cup V_j)\setminus Q\subseteq V(L_{ij})$.
Since $K'$ is connected, we have $V(K')\subseteq V(L_{ij})$.
Since $K'$ was an arbitrary component of $G[Q_i,Q_j]$, it follows that
$$Q_i\cup Q_j\subseteq V(L_{ij}).$$
Note that $V_i\cap Q=Q_i$ and $V_j\cap Q=Q_j$. Then we have
$$V_i\cup V_j=\bigl((V_i\cup V_j)\setminus Q\bigr)\cup Q_i\cup Q_j\subseteq V(L_{ij}).$$
Since $L_{ij}$ is a component of $G[V_i,V_j]$, we also have $V(L_{ij})\subseteq V_i\cup V_j$.
Thus, $V(L_{ij})=V_i\cup V_j$, and so $L_{ij}$ is the unique component of $G[V_i,V_j]$.
Moreover, $L_{ij}$ contains the cycle $a_i a_j b_i b_j a_i$.
Hence, every component of $G[V_i,V_j]$ contains a cycle.

By the preceding arguments, $G[V_i]$ is connected for every $i\in[k]$,
and every component of $G[V_i,V_j]$ contains a cycle for every pair of distinct $i,j\in[k]$.
Therefore, $(V_1,V_2,\ldots,V_k)$ is a $k$ CIST-partition of $G$.
\end{proof}

By Claim~\ref{cl5} and Theorem~\ref{thm:Araki}, $G$ contains $k$ completely independent spanning trees.
\end{proof}

\vspace{5mm}
\noindent
{\bf Declaration of competing interest}
\vspace{3mm}

The authors declare that they have no known competing financial interests or personal relationships that could have appeared to influence the work reported in this paper.

\end{document}